\documentclass[11pt]{amsart}
\usepackage{amsmath}
\usepackage{amssymb}
\usepackage{xcolor}
\newtheorem{thm}{{\bf Theorem}}[section]
\newtheorem{cor}[thm]{{\bf Corollary}}
\newtheorem{lem}[thm]{{\bf Lemma}}
\newtheorem{prop}[thm]{{\bf Proposition}}
\theoremstyle{definition}
\newtheorem{defn}{{ \bf Definition}}
\theoremstyle{remark}
\newtheorem{rem}[thm]{{\bf Remark}}
\newtheorem{exe}[thm]{{\bf  Example}}
\newtheorem*{rem*}{{\bf Remark}}
\numberwithin{equation}{section}

\newcommand{\To}{\longrightarrow}

\newcommand{\R}{\mathbb{R}}
\newcommand{\C}{\mathbb{C}}
\newcommand{\Z}{\mathbb{Z}}
\newcommand{\N}{\mathbb{N}}
\newcommand{\Q}{\mathbb{Q}}
\newcommand{\K}{\mathbb{K}}

\begin{document}
	\title[A Structure theorem for abelian linear semigroup]{A Structure theorem for abelian linear semigroup actions on \(\C^{n}\)}
\author{Adlene Ayadi$^{1}$ and Habib Marzougui$^{2}{}^*$}

\address{Adlene Ayadi$^{1}$,\ Department of Mathematics, Faculty of Sciences of Sfax, Tunisia;}
 \email{adlenesoo@yahoo.com}

\address{Habib Marzougui$^{2}$,\ Department of Mathematics, Faculty of Sciences of Bizerte, Jarzouna 7021, Tunisia.}
\email{habib.marzougui@fsb.rnu.tn}

\thanks{$^{2}{}^*$ Corresponding author}


\begin{abstract} In this paper, we describe the dynamic of every abelian sub-semigroup \( G \) of \( \mathcal{M}_n(\C) \). We prove that if $\overline{G} \cap \mathrm{GL}(n, \C)$ is a group, then there are $r$ $G$-invariant hyperplanes $E_1, \dots, E_r$ of $\C^n$ ($1 \leq r \leq n$) such that $G$ is orbital minimal in $U_G:= \C^n\backslash \underset{i=1}{\overset{r}{\bigcup}}E_i$: for every $u \in U_G$ and $v \in \overline{G(u)} \cap U_G$, $\overline{G(v)} \cap U_G = \overline{G(u)} \cap U_G$. As a consequence, if moreover $G\subset \mathrm{GL}(n, \C)$, then $G$ has height at most $n$. In the particular case where $G$ is an abelian subgroup of \(\mathcal{M}_n(\C)\), we obtain the structure's theorem established in \cite{aAhM05}.
\end{abstract}
\maketitle

\section{\bf Introduction}
Throughout this paper, we denote by $\mathcal{M}_n(\K)$ the set of all $n\times n$ matrices over $\K$, and GL$(n, \K)$ the group of invertible matrices on $\K^n$, where $\K=\R$ or $\C$. Let $G$ be an abelian sub-semigroup of $\mathcal{M}_n(\K)$. By a sub-semigroup of $\mathcal{M}_n(\K)$, we mean a subset of
$\mathcal{M}_n(\K)$ which is stable under multiplication and contains the identity matrix. The
semigroup $G$ has a linear natural action $G \times \K^{\,n} \longrightarrow \K^{\,n}: (A, v)\longrightarrow Av$ on $\K^{\,n}$ ,
where $\K^{\,n}$ carries the usual metric. For a vector
$v\in \K^n$, we define the orbit of $v$ under $G$: $
G(v)=\{\, Av \;:\; A\in G \,\}
\subset \K^n$.
A subset $E\subset\K^n$ is called \emph{$G$–invariant} if for any $A\in G$, $A(E)\subset E$.
A $G$–invariant set $E\subset\K^n$ is called a \emph{minimal set} when it is
closed, nonempty, and no smaller closed $G$–invariant subset lies inside it.
Equivalently, every orbit $L\subset E$ is dense in $E$, that is $\overline{L}=E$.
For example, a closed orbit is a minimal set.
If $V\subset\K^n$ is an open $G$–invariant set, a \emph{minimal set in $V$}
is simply a minimal set for the restricted $G_{| V}$ action of $G$ on $V$.
An orbit $O\subset V$ is called \emph{minimal in $V$} whenever
$\overline{O}\cap V$ is such a minimal set for $G_{| V}$. Denote by $G^* = G\cap \mathrm{GL}(n, \K)$.

\begin{defn} Let $G$ be an abelian sub-semigroup of $\mathcal M_n(\K)$ and let $V$ be a $G^*$-invariant, open subset of $\K^n$. We say that $G$ is \textit{orbital minimal} in $V$ if every orbit in $V$ is minimal in $V$: for every $u\in V$ and $v\in \overline{G(u)} \cap V$, $\overline{G(v)} \cap V = \overline{G(u)} \cap V$.
\end{defn}

 For $u\in \K^n$, denote by $E(u)= \textrm{Vect}(G(u))$ the vector space generated by $G(u)$. We say that $u$ is a \textit{cyclic vector} of $G$ if $E(u)=\K^n$. The semigroup $G$ is called \textit{cyclic} if it has a cyclic vector. Finally we denote by \( \overline{G} \) the closure of \( G \) in \( \mathcal{M}_n(\mathbb{K}) \) with respect to the Euclidean topology.

Some prior results deserve mention.
 Kulikov~\cite{KMS} studied whether minimal sets could appear inside
$\R^n\backslash\{0\}$ and constructed a discrete subgroup of SL$(2,\R)$ whose
action on $\R^2$ has no minimal subset in $\R^2\backslash\{0\}$.
Later, Dal’bo and Starkov~\cite{DFSAN} looked at infinitely generated subgroups
of SL$(2,\R)$ and showed that they can have all orbits dense in $\R^2$. In  \cite{aAhM05}, the authors established a Structure theorem for every abelian subgroup of $\mathcal{M}_n(\K)$ ($\K=\R$ or $\C$). In the present paper, our aim is to extend the structure's theorem in~\cite{aAhM05} and others corollaries to abelian sub-\textbf{semigroups} of $\mathcal{M}_n(\C)$.
\medskip

 Our main results are the following.

\begin{thm}[\bf Structure theorem for semigroups]\label{TTH:30} Let $G$ be an abelian sub-semigroup of $\mathcal M_n(\C)$. Then there are $r$ $G$-invariant hyperplanes $E_1, \dots, E_r$ of $\C^n$ ($1 \leq r \leq n$) such that if $U_G:= \C^n\backslash \underset{i=1}{\overset{r}{\bigcup}}E_i$, then $U_G$ is $G^*$-invariant, dense open connected in $\C^n$ and the following properties are equivalent:\\
(1) $G$ is orbital minimal in $U_G$, \\
 (2) for every $u\in U_G$,
$\overline{G_{|E(u)}}\cap\mathrm{GL}(E(u))$ is a group.
\end{thm}

\begin{cor}\label{CCTH:30}
	Let $G$ be an abelian sub-semigroup of $\mathcal{M}_n(\C)$. \\
	If $\overline{G} \cap \mathrm{GL}(n, \C)$ is a group, then $G$ is orbital minimal in $U_G$.
\end{cor}

 \begin{cor}[Structure theorem for groups, \cite{aAhM05}]\label{C:02} If $G$ is an abelian subgroup of GL$(n,\C)$, then $G$ is \textit{orbital minimal} in $U_G$.
 \end{cor}

\begin{cor}\label{C:global_o-minimal}
Let $G$ be an abelian sub-semigroup of $\mathcal{M}_n(\C)$. Assume that $G$ is cyclic. Then 
$\overline G\cap\mathrm{GL}(n,\C)$ is a group if and only if $G$ is orbital minimal in $U_G$.
\end{cor}

To study the hierarchy of orbits in a $G$-invariant open set $V \subset \mathbb{C}^n$, we recall the following notions:
\
\\
$\bullet$ The \emph{class of an orbit} $O$ of $G$ in $V$ is the union
$$\mathrm{cl}(O): \displaystyle = \underset{\gamma \textrm{ orbit of G}}\cup \{ \gamma: \overline{\gamma} \cap V = \overline{O} \cap V \},$$
where $\overline{\gamma}$ denotes the closure of $\gamma$ in $\mathbb{C}^n$.
\
\\
$\bullet$ An orbit $O$ of $G$ is said to be at \emph{level} $0$ in $V$ if $O$ is minimal in $V$. Inductively, for $p \geq 1$, $O$ is at \emph{level} $p$ in $V$ if every orbit
$
\gamma \subseteq \big(\overline{O} \setminus \mathrm{cl}(O)\big) \cap V$
is at a level $< p$, with at least one orbit at each level $k < p$.
\
\\
$\bullet$ The least upper bound of the levels of orbits of $G$ is called the \emph{height} of $G$ in $V$, denoted $\mathrm{ht}_V(G)$. For example, if $\mathrm{ht}_V(G)$ is finite, say $p$, this means that $p$ is the supremum of $k \in \mathbb{N}$ such that there exist orbits $\gamma_0, \gamma_1, \dots, \gamma_k$ of $G$ with
$
\overline{\gamma_0} \cap V \subsetneq \overline{\gamma_1} \cap V \subsetneq \dots \subsetneq \overline{\gamma_k} \cap V$.

\begin{cor}\label{C:0144}
Let $G$ be an abelian sub-semigroup of $\mathcal{M}_n(\C)$ such that
$\overline{G_{|E(u)}}\cap \mathrm{GL}(E(u))$ is a group for every $u\in\C^n\backslash\{0\}$. Then
$\mathrm{ht}_{\C^n}(G)\leq n$. This is the case in particular if $G\subset \mathrm{GL}(n,\C)$ and $\overline{G}\cap \mathrm{GL}(n,\C)$ is a group.
\end{cor}

\begin{rem}\label{R:counter} The height $\mathrm{ht}_{\C^n}(G)$ of $G$ can be infinite if we remove the condition ``$G\subset \mathrm{GL}(n,\C)$'' in Corollary \ref{C:0144} (cf. Example \ref{E:sharp} and Remark \ref{R:414}).
	\end{rem}

\begin{cor}\label{C:19}
Let $G$ be an abelian sub-semigroup of $\mathrm{GL}(n,\C)$. If $\overline{G}\cap\mathrm{GL}(n,\C)$ is a group, then $G$ admits a
minimal set in $\C^n\backslash\{0\}$.
\end{cor}

\section{\bf Preliminaries and some results}

In this section, we recall some basic definitions and notations which we use in the sequel.
Throughout the paper, $\mathbb{N}$ denotes the set of positive integers while  $\mathbb{Z}_+ = \mathbb{N} \cup \{0\}$
denotes the set of non-negative integers.
We denote by
\
\\
$-$ $\mathbb{K}^{*}: = \mathbb{K}\backslash\{0\}$.\\
$-$ $\textrm{exp}: \mathcal{M}_{n}(\mathbb{K})\longrightarrow \textrm{GL}(n, \mathbb{K})$ defined as $\textrm{exp}(M) = e^M$: the matrix exponential map.
\
\\
$-$ $\mathcal{B}_0 = (e_1, \ldots, e_n)$  the canonical basis of $\mathbb{K}^n$,\\
$-$ $\mathcal{M}_{p,q}(\mathbb{K})$ denotes the set of all $p \times q$ matrices over $\mathbb{K}$.\\
$-$ $I_{n}$ the identity matrix on $\mathbb{K}^n$.\\
$-$ $v^{T}$ denotes the transpose of a row vector $v\in\mathbb{K}^{n}$.\\
$-$ $\mathbb{T}_m(\mathbb{K})$ the set of all $m \times m$ lower triangular matrices over $\mathbb{K}$ having a single eigenvalue for each $m\geq 1$ i.e.,
\[
\begin{bmatrix}
\mu &        &        & 0 \\
a_{2,1} & \mu &        &   \\
\vdots & \ddots & \ddots & \\
a_{m,1} & \cdots & a_{m,m-1} & \mu
\end{bmatrix}
\]
where $a_{i,j} \in \mathbb{K}$ for $1 \leq j < i \leq m$, and $a_{i,j} = 0$ for $j \geq i$.\\
$-$ $\mathbb{T}_m^*(\mathbb{K})=\mathbb{T}_m(\mathbb{K})\cap \textrm{GL}(m, \mathbb{K})$.

\
\\
$-$ Let $r \in \mathbb{N}$. By a partition of $n$, we mean a finite sequence of positive integers
$\eta = (n_{1},\dots,n_{r})$ such that
$\sum_{i=1}^{r}  n_{i}=n$. The number
$r$ is called the {\it length} of the partition.
Given a partition $\eta = (n_{1},\dots,n_{r})$ of $n$, we denote by:

\
\\
$-$ $\mathcal{K}_{\eta}(\mathbb{C}): =
\mathbb{T}_{n_{1}}(\mathbb{C})\oplus\dots\oplus\mathbb{T}_{n_{r}}(\mathbb{C})$.
Obviously $\mathcal{K}_{\eta}(\mathbb{C})$ is a sub-semigroup of $\mathcal{M}_{n}(\mathbb{C})$. In particular:
\
\\
$-$ $\mathcal{K}_{\eta}^{*}(\mathbb{C}): =
\mathcal{K}_{\eta}(\mathbb{C})\cap \textrm{GL}(n, \mathbb{C})$ is a sub-semigroup of $\textrm{GL}(n, \mathbb{C})$.
\
\\
$-$ $u_{\eta} = [e_{\eta,1},\dots, e_{\eta,r}]^{T}\in \mathbb{C}^{n}$, where
$e_{\eta,k} = (1,0,\dots,0)\in \mathbb{C}^{n_{k}}$,\ $1\leq k\leq r$.
\
\\
$-$  $e^{(k)} = [ e^{(k)}_{1},\dots, e^{(k)}_{r}]^{T}\in
\mathbb{C}^{n}$, where for every $1\leq j, k\leq r$, $$e^{(k)}_{j} =
\begin{cases}
	0\in \mathbb{C}^{n_{j}} \ \ \mathrm{ if } \ j\neq k \\
	e_{\eta,k} \ \ \ \ \ \ \  \mathrm{ if } \ j = k \
\end{cases}.$$
\ \\
$-$ $U=\left\{v=\left[v_1,\dots,v_r\right]^T\in \C^n:\ \ v_k\in \C^{*}\times\C^{n_{k}-1},\ 1\leq k \leq r\right\}$.

\begin{prop}\cite[Proposition 2.4]{aAhM14}\label{p:24} Let $G$ be an abelian sub-semigroup of $\mathcal{M}_{n}(\mathbb{C})$. Then there exists a $P\in
	\textrm{GL}(n, \mathbb{C})$ such that $P^{-1}GP$ is an abelian sub-semigroup of $\mathcal{K}_{\eta}(\mathbb{C})$, for some partition $\eta$ of $n$.
\end{prop}

We call $P^{-1}GP$ the {\it normal form} of $G$. This ``normal form'' in the complex case allows us to deduce the results for an arbitrary semigroup.

Let $G$ be an abelian sub-semigroup of $\mathcal{M}_{n}(\mathbb{C})$ and $u\in \mathbb{C}^{n}$. We define:

\
\\
$-$ $\textrm{Vect}(G)$ the vector space generated by $G$.
\\
$-$ $E(u) = \textrm{Vect}(G(u))$: the vector space generated by the orbit $G(u)$.
\
\\
$-$ $\mathrm{g}  = \exp^{-1}(G)\cap \mathrm{Vect}(G)$: the additive semigroup associated to $G$.
\
\\
$-$ $\mathrm{g}_u = \{Bu: B \in \mathrm{g}\}$ the additive semigroup associated to the orbit $G(u)$ of $u$. 
Denote by
 $$U_{G}: = P(U)= \C^n\backslash \underset{i=1}{\overset{r}{\bigcup}}E_i,$$ where $E_i=P\left(\{v\in\C^n:\ v_i\in\{0\}\times\C^{n_{i}-1}\}\right)$, $1\leq i\leq r$, $1\leq r \leq n$. Each $E_i$ is a hyperplane, $G$-invariant and therefore
$U_{G}$ is $G^*$-invariant, dense open subset in $\C^n$. Notice that if $G\neq G^*$, $U_{G}$ is not $G$-invariant. If $G\subset \mathcal{K}_{\eta}(\mathbb{C})$, $U_{G}=U$.

\begin{lem}[\cite{aAhM14}, Lemma 3.3]\label{L:2011} Let $u\in U$. If $B\in \mathcal{K}_{\eta}(\C)$ satisfies $Bu\in U$, then $B \in \mathcal{K}^{*}_{\eta}(\C)$.
\end{lem}

\begin{cor}\label{L:211} Let $G$ be an abelian sub-semigroup of $\mathcal{K}_{\eta}(\C)$. For every $u \in U$, we have: $G(u)\cap U= G^*(u)\cap U$.
\end{cor}

\begin{proof} The proof results directly from Lemma \ref{L:2011}.
\end{proof}

\begin{cor}\label{CSSACTH:30}
	Let $G$ be an abelian sub-semigroup of $\mathcal{K}_{\eta}(\C)$. If $G^*=\{I_n\}$, then for every $u\in U$, $\overline{G(u)}\cap U=\{u\}$.
\end{cor}

\begin{proof} If \(G^* = \{I_n\}\), then by Corollary \ref{L:211}, we have for every $u \in U$,\\ $G(u)\cap U=G^*(u)\cap U=\{u\}$. Since $U$ is open, $\overline{G(u)} \cap U=\overline{G(u)\cap U}\cap U=\{u\}.$
\end{proof}

\begin{lem} \label{l25} Let $G$ be an abelian sub-semigroup of $\mathcal{M}_{n}(\mathbb{C})$. If \( u\in \C^n \) is a cyclic vector of $G$, then $u\in U_G$.
\end{lem}

\begin{proof} Assume that $u\notin U_G$, so $u$ belong to one of the hyperplane $E_i$ (which is $G$-invariant) and therefore $E(u)=\C^n \subset E_i$. Therefore $\C^n = E_i$, a contradiction.
\end{proof}

\begin{lem}\label{l43}  Let $A, B\in \mathbb{T}_m(\mathbb{C})$, $m\geq 1$. If $e^{B} = A$, then $B\in \mathbb{C}[A]$ i.e. $B$ is a polynomial on $A$.
\end{lem}

\begin{proof} Let $\lambda$ and $\mu$ are the unique eigenvalue of $A$ and $B$ respectively.
	If $e^{B} = A$, then $\mu = \log \lambda + 2k\pi i$ for some integer $k\in \Z$. One can decompose $A$ and $B$ as: $A = \lambda I + N_A  \text{ and }  B = \mu I + N_B,$
	where $N_A$ et $N_B$ are nilpotent lower triangular matrices of index less than $m$. We have
	$$e^\mu  e^{N_B} = \lambda e^{N_B} = \lambda I + N_A.$$ Therefore $ e^{N_B} = I + \frac{1}{\lambda}N_A$.
	By applying the Taylor series of the map $\log (I+X)$, we obtain:
	\[ N_B = \sum_{k=1}^{m-1} \frac{(-1)^{k-1}}{k} \left(\frac{1}{\lambda}N_A\right)^k \]
	\[=\sum_{k=1}^{m-1}\frac{(-1)^{k-1}}{k\lambda^k}
	\left(A-\lambda I\right)^k.
	\]
	
	Therefore $N_B \in \mathbb{C}[A]$. Finally, $B = \mu I + N_B \in \mathbb{C}[A]$.
\end{proof}

\begin{lem}\label{l44}  Let $A\in \mathcal{K}^*_{\eta}(\mathbb{C})$. Then there exists $B\in \mathbb{C}[A]$ such that $e^B=A$.
\end{lem}

\begin{proof} Let $\lambda_1,\dots,\lambda_s$ be the distinct eigenvalues of $A$, and choose $\mu_j$ with $e^{\mu_j}=\lambda_j$. By the theorem of interpolation of Lagrange--Sylvester, there is $P\in\C[X]$ such that, for each $j$, the derivatives of $P$ of order less than $n$ at $\lambda_j$ are those of the branch of the logarithm defined near $\lambda_j$ with value $\mu_j$ at $\lambda_j$. Then $B:=P(A)$ satisfies $e^B=A$.
\end{proof}

\noindent Notice that a matrix $B\in\mathcal{K}_{\eta}(\C)$ with $e^B=A$ need not belong to $\C[A]$: take $\eta=(1,1)$, $A=I_2$ and $B=\mathrm{diag}(0,2i\pi)$.

\begin{lem}\label{L:vectG} Let $G$ be an abelian sub-semigroup of $\mathcal K_{\eta}(\C)$. Then $\mathrm{Vect}(G)$ is a commutative subalgebra of $\mathcal{M}_n(\C)$, and for every $A\in\mathrm{Vect}(G)\cap\mathrm{GL}(n,\C)$ there exists $B\in\mathrm{Vect}(G)$ such that $e^B=A$.
\end{lem}

\begin{proof}  Let $A, B\in \mathrm{Vect}(G)$. One can write
	\[
	A=\sum_{i=1}^{p}\alpha_iA_i,\qquad
	B=\sum_{j=1}^{q}\beta_jB_j,
	\]
	where $A_i,B_j\in G$ and $\alpha_i, \beta_j\in \C$. Since $G$ is an abelian semigroup, we have
	\[
	AB=\sum_{i=1}^{p}\sum_{j=1}^{q}\alpha_i\beta_jA_iB_j\in\mathrm{Vect}(G).
	\] Hence $\mathrm{Vect}(G)$ is a subalgebra of
	$\mathcal{M}_n(\C)$. Moreover, $AB=BA$ since $
	A_iB_j=B_jA_i, \textrm{ for all }\,i,j$. Therefore $\mathrm{Vect}(G)$ is commutative.
	
	Now let $A\in\mathrm{Vect}(G)\cap\mathrm{GL}(n,\C)$. Since $\mathrm{Vect}(G)\subset\mathcal K_{\eta}(\C)$, Lemma \ref{l44} gives $B\in\C[A]\subset\mathrm{Vect}(G)$ with $e^B=A$.
\end{proof}

\section{\bf Parametrization}

Consider an abelian sub-semigroup \(G\) of \( \mathcal{K}_{\eta}(\mathbb{C})\) and \(u\in \mathbb{C}^n \backslash \{0\}\). Recall that \( E(u)= \textrm{Vect}(G(u))\) is \( G \)-invariant, so we define the linear map:
\[
\Phi_{u}: \mathrm{Vect}(G_{| E(u)}) \longrightarrow E(u)
\]
\[
A \longmapsto A u
\]

\begin{prop}\label{p:41}
    For every \( u \in \mathbb{C}^n \backslash \{0\} \), \( \Phi_u \) is a linear isomorphism.
\end{prop}

\begin{proof}
    By construction, \( \Phi_u \) is surjective since \( \Phi_u(\mathrm{Vect}(G_{| E(u)})) = E(u) \).

    To show that \( \Phi_u \) is injective, let \( A \in \mathrm{Ker}(\Phi_u) \) and \( x \in E(u) \). Then \( A u = 0 \) and \( x = B u \), for some \( B \in \mathrm{Vect}(G_{|E(u)}) \). As \( \mathrm{Ker}(\Phi_u) \subset \mathrm{Vect}(G_{| E(u)}) \), we have \( A x =A(Bu)=B(Au)= 0 \). Hence $A=0$ and so  \( \Phi_u \) is injective. We conclude that \( \Phi_u \) is an isomorphism.
\end{proof}

\begin{cor}\label{C:5}
    For any \( u \in \mathbb{C}^{n} \backslash \{0\} \), we have \( \Phi_{u}^{-1}(G(u)) = G_{|E(u)} \) and \( \Phi_{u}^{-1}(\mathrm{g} _{u}) = \mathrm{g} _{|E(u)} \).
\end{cor}

\begin{proof}  By definition of $\Phi_u$, for every $A\in G_{|E(u)}$, $A=B_{|E(u)}$ with $B\in G$. We have
$
\Phi_u(A)=Bu= Au\in G(u),$
and hence
$
G_{|E(u)}\subset \Phi_u^{-1}(G(u)).$
Conversely, let $A\in\Phi_u^{-1}(G(u))$. Then $
Au=Bu$,
for some $B\in G$. Since $A,B_{|E(u)}\in\mathrm{Vect}(G_{|E(u)})$ and
$\Phi_u$ is injective by Proposition \ref{p:41}, thus
$
A=B_{|E(u)}$.
Therefore, $
\Phi_u^{-1}(G(u))\subset G_{|E(u)}$. In result, $
\Phi_u^{-1}(G(u))= G_{|E(u)}$.

Now let $A\in\Phi_u^{-1}(\mathrm g_u)$, then
$Au=Bu$
for some $B\in\mathrm g$. By definition, $\mathrm g\subset \mathrm{Vect}(G)$. Hence, restricting to the invariant subspace $E(u)$,
we get
$
\mathrm g_{|E(u)}\subset\mathrm{Vect}(G_{|E(u)}).$ Thus
$
B_{|E(u)}\in\mathrm{Vect}(G_{|E(u)}),$
and then (since $\Phi_u$ is an isomorphism),
$
A=B_{|E(u)}\in\mathrm g_{|E(u)}.$ Consequently
$
\Phi_u^{-1}(\mathrm g_u)\subset\mathrm g_{|E(u)}$.

Conversely, if
$A\in\mathrm g_{|E(u)}$, then $A=B_{|E(u)}$ for some $B\in\mathrm g$, and
$$
\Phi_u(A)=Au=Bu\in\mathrm g_u.$$ Thus $\mathrm g_{|E(u)}\subset \Phi_u^{-1}(\mathrm g_u)$. We conclude that $
\Phi_u^{-1}(\mathrm g_u)=\mathrm g_{|E(u)}$.
\end{proof}

\begin{cor}\label{CCT:2011} Let \( G \) be an abelian sub-semigroup of \( \mathcal{K}_{\eta}(\mathbb{C})\) and let $u\in \C^n$ a cyclic vector of $G$. If $v\in U$, there exists $A\in \textrm{Vect}(G)\cap\mathrm{GL}(n,\C)$ such that $
v=Au$ and $\mathrm g_v=A(\mathrm g_u).$
\end{cor}

\begin{proof} Since $E(u)=\C^n$, so $u\in U$, indeed, otherwise $Gu$ is contained in one of the
	$G$-invariant subspaces $$H_k: = \{v=\left[v_1,\dots,v_r\right]^T\in \C^n: v_k\in \{0\}\times\C^{n_{k}-1}\},$$ for some $1\leq k \leq r$. Thus $E(u)=\C^n\subset H_k$, a contradiction. Proposition \ref{p:41} implies that there exists
$A\in\mathrm{Vect}(G)$ such that $v=Au$. Thus by Lemma \ref{L:2011}, $A\in\mathrm{GL}(n,\C)$. On the other hand, $\mathrm{g}_v = \{Dv:\ D\in \mathrm{g}\} = \{D(Au): D\in \mathrm{g}\}
		\  =\{A(Du):  D\in \mathrm{g}\}$
(since $D\in \mathrm{g}\subset\mathrm{Vect}(G)$ and so $DA=AD$). Therefore $\mathrm{g}_v  = A\left(\mathrm{g}_u\right)$.
\end{proof}

\begin{prop}\label{p:15}
    Let \( G \) be an abelian sub-semigroup of \( \mathcal{K}_{\eta}(\mathbb{C})\) and let $u\in \C^n$ a cyclic vector of $G$. Then $
        \exp(\Phi_{u}^{-1}(\C^n)) \subset \Phi_{u}^{-1}(U).$
\end{prop}

\begin{lem}\label{L:10}
    Let \( G \) be an abelian sub-semigroup of \( \mathbb{T}_{n}(\mathbb{C}) \) and let $u\in \C^n$ a cyclic vector of $G$. Then ~ $
        \exp(\Phi_{u}^{-1}(\mathbb{C}^{n})) \subset \Phi_{u}^{-1}(\mathbb{C}^{*} \times \mathbb{C}^{n-1}).$
\end{lem}

\begin{proof} We have \( U = \mathbb{C}^{*}\times \mathbb{C}^{n-1} \). Recall that \( \textrm{Vect}(G) \) is the subalgebra of \( \mathcal{M}_{n}(\mathbb{C}) \) generated by \( G \). For any \( A\in \textrm{Vect}(G) \), we have \( A^{k}\in \textrm{Vect}(G) \) for every \( k \in \mathbb{Z}_+ \), so \( e^{A} = \sum_{k \in \mathbb{Z}_+} \frac{A^{k}}{k!} \in \textrm{Vect}(G) \). Therefore we have that exp$(\textrm{Vect}(G))\subset \textrm{Vect}(G)$. Since \( E(u) = \mathbb{C}^{n} \), we have
    $$\exp(\Phi_{u}^{-1}(\mathbb{C}^{n})) = \exp(\textrm{Vect}(G))\subset \textrm{Vect}(G) = \Phi_{u}^{-1}(\mathbb{C}^{n}).$$ As $G\subset  \mathbb{T}_{n}(\mathbb{C})$ and $u\in \mathbb{C}^{*}\times \mathbb{C}^{n-1}$, so    $$\exp(\Phi_{u}^{-1}(\mathbb{C}^{n})) \subset  \Phi_{u}^{-1}(\mathbb{C}^{n})\cap  \mathbb{T}^{*}_{n}(\mathbb{C})\subset
    \Phi_{u}^{-1}(\mathbb{C}^{*} \times \mathbb{C}^{n-1}).$$
\end{proof}

\begin{proof}[Proof of Proposition~\ref{p:15}] Set $\eta = (n_{1},\dots,n_{r})$ such that
	$\sum_{i=1}^{r}  n_{i}=n$ and write \( u = [u_{1}, \dots, u_{r}]^{T} \in \prod_{k=1}^{r} \mathbb{C}^{n_{k}} \). Let $G_k$ be the sub-semigroup of $\mathbb{T}_{n_k}(\C)$ defined as $G_k=\{A_k: A=\textrm{diag}(A_1,\dots,A_k,\dots, A_r)\in G\}$. Since $E(u)=\C^n$, so $E_k(u_k)=C^{n_k}$, where $E_k(u_k)=\textrm{Vect}(G_k(u_k))$. Since $$ \exp_{|\mathcal{K}_{\eta}(\mathbb{C})} = \exp_{|\mathbb{T}_{n_{1}}(\mathbb{C})} \oplus \dots \oplus \exp_{|\mathbb{T}_{n_{r}}(\mathbb{C})}$$ and \( \Phi_{u}^{-1} = \Phi_{u_{1}}^{-1} \oplus \dots \oplus \Phi_{u_{r}}^{-1} \), so by Lemma~\ref{L:10}, we have
    \[
    \exp(\Phi_{u}^{-1}(\mathbb{C}^{n})) = \prod_{k=1}^{r} \exp_{|\mathbb{T}_{n_{k}}(\mathbb{C})} \left( \Phi_{u_{k}}^{-1}(\mathbb{C}^{n_{k}}) \right) \subset \prod_{k=1}^{r} \Phi_{u_{k}}^{-1}(\mathbb{C}^{*} \times \mathbb{C}^{n_{k}-1}) = \Phi_{u}^{-1}(U).\]
\end{proof}

 Let $u\in \C^n$ a cyclic vector of $G$. Define the map $$f_u: = \Phi_{u} \circ \exp_{|\Phi_{u}^{-1}(\C^n)} \circ \Phi_{u}^{-1} : \C^n \longrightarrow U.$$

\begin{cor}\label{C:6}  Let \( G \) be an abelian sub-semigroup of \( \mathcal{K}_{\eta}(\mathbb{C})\). Let $u\in \C^n$ a cyclic vector of $G$. Then the map $f_u$ is well defined and it is a local diffeomorphism.
\end{cor}

\begin{proof} The map $f_u$ is well defined by Proposition \ref{p:15}. Here $\Phi_u^{-1}(\C^n)=\mathrm{Vect}(G)$ is a commutative algebra, so the differential of $\exp_{|\mathrm{Vect}(G)}$ at $B$ is the map $H\longmapsto e^{B}H$ of $\mathrm{Vect}(G)$, which is invertible with inverse $H\longmapsto e^{-B}H$. Hence $\exp_{|\mathrm{Vect}(G)}$ is a local diffeomorphism, and as $\Phi_{u}$ is an isomorphism (Proposition \ref{p:41}), so is $f_u$.
\end{proof}


\begin{lem}\label{L:6} Let $G$ be an abelian sub-semigroup of $\mathcal{K}_{\eta}(\C)$. Let $u\in \C^n$ a cyclic vector of $G$. We have:
	\begin{itemize}
	 \item[(i)] exp$(\mathrm{g}) =G^*$.
	  \item[(ii)] $f_u\left(\mathrm{g} _u\right)=G^{*}(u)$.
		\end{itemize}
\end{lem}

\begin{proof} By definition
$\mathrm{g} = \exp^{-1}(G) \cap \mathrm{Vect}(G)$. 
(i) We have
$\exp(\mathrm{g}) \subseteq G \cap \textrm{GL}(n, \mathbb{C}) = G^*.$
 For the converse, let $A\in G^*$. By Lemma \ref{L:vectG}, there
exists $B\in \mathrm{Vect}(G)$ such that $e^B = A$. Hence, $B\in \exp^{-1}(G)\cap \mathrm{Vect}(G) = \mathrm{g}$, and then $A\in \exp(\mathrm{g})$. It follows that $\exp(\mathrm{g}) = G^*$.
\\

(ii) We have \begin{align*}
f_u\left(\mathrm{g} _u\right)& = \Phi_{u} \circ \exp_{|\Phi_{u}^{-1}(\mathbb{C}^{n})} \circ \Phi_{u}^{-1}\left( \mathrm{g}_u\right)\\
\ & = \Phi_{u} \circ \exp_{|\Phi_{u}^{-1}(\mathbb{C}^{n})} \left(\mathrm{g}\right) ~ (\textrm{Corollary}~ \ref{C:5})\\
\ & = ~ \Phi_{u}\left(G^{*}\cap \textrm{Vect}(G)\right) ~(\textrm{by } (i))\\
\ & = ~ \Phi_{u}\left(G^{*}\right)\\
\ & = G^{*}(u).
\end{align*}
\end{proof}

\section{\bf On orbital minimality}
\medskip

\subsection{\bf Proof of Theorem \ref{TTH:30} and Corollary \ref{C:global_o-minimal}}

\begin{lem}\label{c46} Let $G$ be an abelian sub-semigroup of $\mathcal{K}_{\eta}(\C)$. Let $u, v\in U$ such that $v\in E(u)$. Then $E(u)= E(v)$. In particular, $u$ is cyclic if only if so is $v$.
\end{lem}

\begin{proof} By Proposition \ref{p:41}, there exists
	$A\in\mathrm{Vect}(G_{|E(u)})$ such that $v=Au$. Write $A=B_{|E(u)}$ with $B\in\mathrm{Vect}(G)$ (such a $B$ need not be unique). Since $Bu=v\in U$, Lemma \ref{L:2011} gives $B\in\mathcal{K}^*_{\eta}(\C)$. Hence $E(v)=B(E(u))\subset E(u)$, and therefore $E(u)= E(v)$ since $B$ is invertible.
\end{proof}

\begin{lem}\label{LLL:30}
	Let $G$ be an abelian sub-semigroup of $\mathcal{K}_{\eta}(\C)$. Let $u \in \C^n$ a cyclic vector of $G$, then $u\in U$ (by Lemma \ref{l25}). Hence for every $v \in U$, there exists $B\in \mathrm{Vect}(G) \cap \mathrm{GL}(n, \C)$ such that $v=Bu$.
\end{lem}

\begin{proof}  
	By Proposition~\ref{p:41},
	there exists $B \in \mathrm{Vect}(G)$ such that
	$v = Bu$.
	Lemma~\ref{L:2011} implies that $B$ is invertible, so that
	$B \in \mathrm{Vect}(G) \cap \textrm{GL}(n,\C)$.
\end{proof}

\begin{cor}\cite[Lemma 3.4]{aAhM14}\label{c:4n} Let $G$ be an abelian sub-semigroup of $\mathcal{M}_n(\C)$. If $G$ has a dense orbit in $\C^n$, then every orbit in $U_G$ is dense in $\C^n$.
\end{cor}

\begin{proof}  By conjugation, we may assume that $G\subset\mathcal{K}_{\eta}(\C)$. Let $u\in\C^n$ with $\overline{G(u)}=\C^n$ and let $v\in U$. Then $u\in U$, since the complement of $U$ is a finite union of $G$-invariant hyperplanes. Moreover, $u$ is a cyclic vector of $G$ (since $G(u)\subset E(u)$ and so $E(u)=\C^n$). By Lemma \ref{LLL:30}, there exists $B\in\operatorname{Vect}(G)\cap \textrm{GL}(n,\C)$ such that $v=Bu$. Therefore, $$\overline{G(v)}
		=B(\overline{G(u)})
		=\C^n.$$
\end{proof}

\begin{prop}\label{Lpp:30}
	Let $G$ be an abelian sub-semigroup of $\mathcal{K}_{\eta}(\C)$, let $u\in U$, and let $C\in \mathrm{Vect}(G_{|E(u)}) \cap \mathrm{GL}(E(u))$. Then $Cu \in \overline{G(u)} \cap U$ if and only if $C \in \overline{G_{|E(u)}} \cap \mathrm{GL}(E(u))$.
\end{prop}

\begin{proof}
	Since $\Phi_u$ is a linear isomorphism onto the closed subspace $E(u)$ (Proposition \ref{p:41}) and $G(u)=\Phi_u(G_{|E(u)})$, we have $\overline{G(u)}=\Phi_u\big(\overline{G_{|E(u)}}\big)$. Hence $Cu\in\overline{G(u)}$ if and only if $C\in\overline{G_{|E(u)}}$. It remains to show that $Cu\in U$. Write $C=B_{|E(u)}$ and $C^{-1}=D_{|E(u)}$ with $B, D\in\mathrm{Vect}(G)$; this is possible since $C^{-1}$ is a polynomial on $C$. Then $DB\in\mathrm{Vect}(G)$ and $DBu=u\in U$. By Lemma \ref{L:2011}, $DB$ is invertible, so $B$ is invertible and $Cu=Bu\in U$.
\end{proof}

\begin{prop}\label{PP:30}
	Let $G$ be an abelian sub-semigroup of $\mathcal{K}_{\eta}(\C)$ and let $u\in U$. Then $G_{|E(u)}$ is orbital minimal in $U\cap E(u)$ if and only if $\overline{G_{|E(u)}}\cap\mathrm{GL}(E(u))$ is a group.
\end{prop}

\begin{proof} Set $E:=E(u)$ and $K:=\overline{G_{|E}}\cap\mathrm{GL}(E)$. Notice that $K$ is an abelian semigroup containing $I_E$.
	
	Assume that $G_{|E}$ is orbital minimal in $U\cap E$, and let $C\in K$. By Proposition \ref{Lpp:30}, $Cu\in\overline{G(u)}\cap U$. By orbital minimality, $u\in\overline{G(Cu)}$: there is a sequence $(A_m)_{m\geq 1}$ in $G$ such that $A_mCu\to u$, that is, $\Phi_u(A_{m|E}C)\to\Phi_u(I_E)$, as $m\to +\infty$. Since $\Phi_u^{-1}$ is continuous, $A_{m|E}C\to I_E$. Hence $A_{m|E}\to C^{-1}$ and $C^{-1}\in K$. Therefore $K$ is a group.
	
	Conversely, assume that $K$ is a group. Let $v\in U\cap E$ and let
	$w\in\overline{G(v)}\cap U$. By Lemma \ref{c46}, $E(v)=E$. By Proposition \ref{p:41}, there is $C\in\mathrm{Vect}(G_{|E})$ such that $w=Cv$, and $C\in\mathrm{GL}(E)$ by Lemma \ref{L:2011}, applied to any $B\in\mathrm{Vect}(G)$ with $B_{|E}=C$. Proposition \ref{Lpp:30}, applied to the vector $v$, gives $C\in K$. Hence $C^{-1}\in K$, and so $v=C^{-1}w\in\overline{G(w)}$. Therefore $\overline{G(v)}\cap U=\overline{G(w)}\cap U$, and $G_{|E}$ is orbital minimal in $U\cap E$.
\end{proof}

\begin{lem}\label{lem:13}
		Let $G$ be an abelian sub-semigroup of $\mathcal{K}_{\eta}(\C)$.
		Then the following properties are equivalent:
		\begin{itemize}
			\item[(1)]  $G$ is orbital minimal in $U$
			\item[(2)] for\ every $u\in U$, $G_{| E(u)}$ is orbital minimal in $U\cap E(u)$.
		\end{itemize}
\end{lem}

\begin{proof}
	For each $u \in U$,  $E(u)$ is $G$-invariant. Thus, for any $v \in E(u)$, $G_{\mid E(u)}(v) = G(v) \subset E(u)$. Since $E(u)$ is closed, so
	\begin{equation}\label{eq:closures}
		\overline{G_{\mid E(u)}(v)}^{\,E(u)} \cap \bigl(U \cap E(u)\bigr) = \overline{G(v)}^{\,\mathbb{C}^n} \cap U, \quad \ \textrm{for all } v \in E(u).
	\end{equation}
	
	\noindent $(\Leftarrow)$ Assume that for every $u \in U$, $G_{\mid E(u)}$ is orbital minimal in $U \cap E(u)$. To show that $G$ is orbital minimal in $U$, fix $u \in U$ and let $v \in \overline{G(u)} \cap U$. Since  $\overline{G(u)} \subset E(u)$, hence $v \in U \cap E(u)$. By the orbital minimality assumption on $G_{\mid E(u)}$, we have $\overline{G_{\mid E(u)}(v)}^{\,E(u)} \cap (U \cap E(u)) = \overline{G_{\mid E(u)}(u)}^{\,E(u)} \cap (U \cap E(u))$. Applying \eqref{eq:closures} and the identity $G_{\mid E(u)}(u) = G(u)$ directly gives:
	\[
	\overline{G(v)}^{\,\mathbb{C}^n} \cap U = \overline{G(u)}^{\,\mathbb{C}^n} \cap U.
	\]
	Thus, $G$ is orbital minimal in $U$.
	
	\medskip
	\noindent $(\Rightarrow)$ Assume that $G$ is orbital minimal in $U$. Fix $u \in U$ and let \\ 
	$v \in \overline{G_{\mid E(u)}(u)}^{\,E(u)} \cap (U \cap E(u))$. Since $\overline{G_{\mid E(u)}(u)}^{\,E(u)} = \overline{G(u)}^{\,\mathbb{C}^n}$, it follows that $v \in \overline{G(u)}^{\,\mathbb{C}^n} \cap U$. By the orbital minimality of $G$ in $U$, we have \\ $\overline{G(v)}^{\,\mathbb{C}^n} \cap U = \overline{G(u)}^{\,\mathbb{C}^n} \cap U$. Since both $u$ and $v$ belong to $E(u)$, applying \eqref{eq:closures} yields:
	\[
	\overline{G_{\mid E(u)}(v)}^{\,E(u)} \cap (U \cap E(u)) = \overline{G_{\mid E(u)}(u)}^{\,E(u)} \cap (U \cap E(u)).
	\]
	Hence, $G_{\mid E(u)}$ is orbital minimal in $U \cap E(u)$ for every $u \in U$.
\end{proof}
\medskip

\begin{proof}[Proof of Theorem \ref{TTH:30}] Let $G$ be an abelian sub-semigroup of $\mathcal{M}_n(\C)$ and let $P\in
		\textrm{GL}(n, \mathbb{C})$ such that $P^{-1}GP$ is an abelian sub-semigroup of $\mathcal{K}_{\eta}(\mathbb{C})$, for some partition $\eta$ of $n$ (Proposition \ref{p:24}). Then it is easy to check that $G$ is orbital minimal in $U_G=P(U)$ if and only if $P^{-1}GP$ is orbital minimal in $U$. So one can assume that $G$ is an abelian sub-semigroup of $\mathcal{K}_{\eta}(\mathbb{C})$. By Lemma \ref{lem:13}, $G$ is orbital minimal in $U$ if and only if $G_{\mid E(u)}$ is orbital minimal in $U \cap E(u)$ for every $u \in U$. The equivalence of (1) and (2) follows immediately by applying Proposition \ref{PP:30} to each $u\in U$.
\end{proof}
\medskip
 
 \begin{proof}[Proof of Corollary \ref{C:global_o-minimal}]
By conjugation, we may assume that $G\subset\mathcal{K}_{\eta}(\C)$. Let $u\in\C^n$ with $E(u) = \mathbb{C}^n$; then $u\in U$ by Lemma \ref{l25}, $G_{|E(u)} = G$ and $\mathrm{GL}(E(u)) = \mathrm{GL}(n, \mathbb{C})$. If $G$ is orbital minimal in $U$, then $\overline{G}\cap\mathrm{GL}(n,\C)$ is a group by Theorem \ref{TTH:30}. The converse is Corollary \ref{CCTH:30}.
\end{proof}

\begin{rem}\label{R:closure} For $u\in\C^n$, we have $\overline{G}_{|E(u)}\subset\overline{G_{|E(u)}}$, and the inclusion may be strict. Here $\overline{G}_{|E(u)}=\{B_{|E(u)}: B\in\overline{G}\}$. Indeed, let consider the following example:
 \end{rem}
 
 \begin{exe} \label{exam412}
 	Take $n=2$, $u=e_1$, $E(u)=\C e_1$ and
 	\[
 	G=\{\mathrm{diag}(2^{-k},\,2^{k}) : k\in\Z_+\}.
 	\]
 \end{exe}
 Then $G$ is closed in $\mathcal{M}_2(\C)$, since $2^k\to +\infty$, as $k\to +\infty$. So $\overline{G}=G$ and $\overline{G}_{|E}=\{2^{-k}: k\in\Z_+\}$. But $G_{|E}=\{2^{-k}: k\in\Z_+\}$ has closure $\{2^{-k}: k\in\Z_+\}\cup\{0\}$, which contains $0$.
 So the inclusion is strict. Note that $e_1\notin U_G$. 
 \medskip
 
 \textit{Question}. Does Corollary \ref{C:global_o-minimal} remain true without the cyclicity of $G$?
 
\subsection{On the restriction $G_{|E(u)}$}

 \begin{prop}\label{p:47}
 	Let $G$ be an abelian sub-semigroup of $\mathcal{M}_n(\C)$. If $\overline{G}\cap\mathrm{GL}(n,\C)$ is a group, then for every $u\in U_G$, $\overline{G_{|E(u)}}\cap\mathrm{GL}(E(u))$ is a group.
 \end{prop}
 
 We need the following proposition.
 \begin{lem}\label{L:inv} Let $u\in U$ and let $E$ be a vector subspace of $\C^n$ containing $u$. If $B\in \mathcal{K}_{\eta}(\C)$ satisfies $B(E)\subset E$ and $B_{|E}$ is invertible, then $B \in \mathcal{K}^{*}_{\eta}(\C)$.
 \end{lem}
 
 \begin{proof} One can write $B = \text{diag}(B_1, \dots, B_r)$, where $B_k\in \mathbb{T}_{n_{k}}(\C)$, $k=1, \dots, r$, and let $\mu_k$ be the unique eigenvalue of $B_k$. Write also $u=[u_1,\dots,u_r]^T$ with $u_k=(u_{k,1},\dots,u_{k,n_k})\in\C^{n_k}$. Since $B_{|E}$ is invertible and $u\in E$, there exists $w=[w_1,\dots,w_r]^T\in E$ such that $Bw=u$. As $B_k$ is lower triangular with diagonal entries equal to $\mu_k$, the first coordinate of $B_kw_k$ is $\mu_kw_{k,1}$. So
 	$$u_{k,1}=\mu_kw_{k,1}, \quad 1\leq k\leq r.$$
 	Since $u\in U$, $u_{k,1}\neq 0$ and therefore $\mu_k\neq 0$, for every $1\leq k\leq r$. Hence $\det B=\prod_{k=1}^{r}\mu_k^{n_k}\neq 0$ and so $B \in \mathcal{K}^{*}_{\eta}(\C)$.
 \end{proof}
 
 \begin{proof}[Proof of Proposition \ref{p:47}] Let $P\in \textrm{GL}(n, \C)$ such that $P^{-1}GP$ is an abelian sub-semigroup of $\mathcal{K}_{\eta}(\C)$. Then $P$ maps $U$ onto $U_G$ and for every $v\in\C^n$, $E(Pv)=P(E'(v))$, where $E'(v)=\textrm{Vect}(P^{-1}GP(v))$. Moreover, conjugation by $P$ preserves closures and invertibility. So one can assume that $G$ is an abelian sub-semigroup of $\mathcal{K}_{\eta}(\C)$ and $u\in U$.
 	
 	Set $E:=E(u)$ and $H:=\overline{G}\cap\mathrm{GL}(n,\C)$. As $E$ is $G$-invariant, it is invariant by every element of $\textrm{Vect}(G)$. Define the linear map
 	\[
 	\rho: \mathrm{Vect}(G) \longrightarrow \mathrm{End}(E)
 	\]
 	\[
 	B \longmapsto B_{|E}
 	\]
 	Then $\rho$ is continuous and $\rho(G)=G_{|E}$. As $\mathrm{Vect}(G)$ is a finite dimensional vector space containing $G$, hence it is closed and so $\overline{G}\subset \mathrm{Vect}(G)$. By the continuity of $\rho$, we have
 	\begin{equation}\label{eq:rho}
 		\rho(\overline{G})\subset\overline{\rho(G)}=\overline{G_{|E}}.
 	\end{equation}
 	
 	Let $K:=\overline{G_{|E}}\cap\mathrm{GL}(E)$. We have $I_E=\rho(I_n)\in K$. Let $C, C'\in K$ and let $(A_m)_{m\geq1}$, $(A'_m)_{m\geq1}$ be two sequences in $G$ such that $\rho(A_m)\to C$ and $\rho(A^{\prime}_m)\to C^{\prime}$, as $m\to+\infty$. Then $\rho(A_mA'_m)\to CC^{\prime}$, as as $m\to+\infty$, with $A_mA^{\prime}_m\in G$, and $CC^{\prime}\in \mathrm{GL}(E)$. Thus $CC^{\prime}\in K$ and so $K$ is a semigroup.
 	
 	It remains to show that $K$ is closed under inversion. Let $C\in K$ and let $(A_m)_{m\geq1}$ be a sequence in $G$ such that $\rho(A_m)\to C$, as $m\to+\infty$. Since $\mathrm{GL}(E)$ is open in $\mathrm{End}(E)$, there exists $m_0\geq 1$ such that $\rho(A_m)\in \mathrm{GL}(E)$ for every $m\geq m_0$. By Lemma \ref{L:inv}, $A_m\in G\cap\mathrm{GL}(n,\C)\subset H$ for every $m\geq m_0$. Since $H$ is a group, so $A_m^{-1}\in H\subset \overline{G}$.
 	
 	On the other hand, $A_m$ is injective and $A_m(E)\subset E$, so $A_m(E)=E$ (since $E$ is finite dimensional). Therefore $A_m^{-1}(E)=E$ and $\rho(A_m^{-1})=(\rho(A_m))^{-1}$. By (\ref{eq:rho}), $(\rho(A_m))^{-1}\in \overline{G_{|E}}$ for every $m\geq m_0$. By the continuity of the inversion on $\mathrm{GL}(E)$, $(\rho(A_m))^{-1}\to C^{-1}$, as $m\to+\infty$. As $\overline{G_{|E}}$ is closed, it follows that $C^{-1}\in\overline{G_{|E}}\cap\mathrm{GL}(E)=K$. We conclude that $K$ is a group.
 \end{proof}
 
 \begin{rem}\label{R:sharp} The following example shows that the condition $u\in U_G$ cannot be removed in Proposition \ref{p:47}.
 \end{rem}
 
 \begin{exe}\label{E:sharp}
 	Let $G=\{I_2\}\cup\{\mathrm{diag}(2^k,0):\ k\in\N\}$. Then $G$ is an abelian sub-semigroup of $\mathcal{M}_2(\C)$ such that $\overline{G}\cap\mathrm{GL}(2,\C)$ is a group, but $\overline{G_{|E(e_1)}}\cap\mathrm{GL}(E(e_1))$ is not a group.
 \end{exe}
 
 \begin{proof} Here $G\subset\mathcal{K}_{\eta}(\C)$ with $\eta=(1,1)$, so $U_G=U=(\C^*)^2$ and $e_1\notin U_G$. Since $G$ is closed in $\mathcal{M}_2(\C)$ and every $\mathrm{diag}(2^k,0)$, $k\in\N$, is not invertible, we have $\overline{G}\cap\mathrm{GL}(2,\C)=\{I_2\}$, which is a group. On the other hand, $E(e_1)=\C e_1$ and $G_{|E(e_1)}$ is identified to $\{2^k:\ k\in\Z_+\}$, which is closed in $\C$. Hence
 	$$\overline{G_{|E(e_1)}}\cap\mathrm{GL}(E(e_1))=\{2^k:\ k\in\Z_+\},$$
 	which is not a group. Notice that $\mathrm{diag}(2,0)$ is invertible on $E(e_1)$ but not on $\C^2$.
 \end{proof}
 
 \begin{prop}\label{P:strong} Let $G$ be an abelian sub-semigroup of $\mathcal{M}_n(\C)$. If $G\subset \mathrm{GL}(n,\C)$ and $\overline{G}\cap \mathrm{GL}(n,\C)$ is a group, then for every $u\neq 0$, $\overline{G_{|E(u)}}\cap\mathrm{GL}(E(u))$ is a group.
 \end{prop}

\begin{proof} Let $H:=\overline{G}\cap\mathrm{GL}(n,\C)$, let $u\neq 0$, $E:=E(u)$ and $T:=\overline{G_{|E}}$. Notice that $T$ is stable under multiplication.

Let $A\in G$. Then $A\in H$ since $G\subset \mathrm{GL}(n,\C)$, and therefore $A^{-1}\in H\subset\overline{G}$: there is a sequence $(B_m)_{m\geq 1}$ in $G$ with $B_m\to A^{-1}$. Since $E$ is closed and $B_m(E)\subset E$, we get $A^{-1}(E)\subset E$ and $B_{m|E}\to (A^{-1})_{|E}=(A_{|E})^{-1}$. Hence $(A_{|E})^{-1}\in T$.

Now let $C\in T\cap\mathrm{GL}(E)$ and let $(C_m)_{m\geq 1}$ be a sequence in $G_{|E}$ with $C_m\to C$. By the previous step, $C_m^{-1}\in T$. Since the inversion is continuous on $\mathrm{GL}(E)$, $C_m^{-1}\to C^{-1}$, and since $T$ is closed, $C^{-1}\in T$. Therefore $T\cap\mathrm{GL}(E)$ is a group.
\end{proof}
 \subsection{\bf Proof of Corollaries \ref{CCTH:30}-\ref{C:02} and \ref{C:0144}-\ref{C:19} 
}

 \begin{proof}[Proof of Corollary \ref{CCTH:30}]
	Since $\overline{G}\cap \mathrm{GL}(n,\C)$ is a group, so by Proposition \ref{p:47}, for every $u\in U_G$, $\overline{G_{|E(u)}}\cap \mathrm{GL}(E(u))$ is also a group. Applying Theorem \ref{TTH:30} to $G$ yields the result.
\end{proof}

\begin{proof}[Proof of Corollary \ref{C:02}] This follows from Corollary \ref{CCTH:30} since if $G$ is a group, then so is $\overline{G} \cap \textrm{GL}(n, \C)$.
\end{proof}

\begin{proof}[Proof of Corollary \ref{C:0144}]
	By conjugation, we may assume that $G\subset\mathcal{K}_{\eta}(\C)$. We first show that, under the assumption of the statement,
	\begin{equation}\label{eq:dim}
		\overline{G(v)}\subsetneq\overline{G(u)}\ \Longrightarrow\ \dim E(v)<\dim E(u).
	\end{equation}
	Since $E(u)$ is closed and $G$-invariant and $v\in\overline{G(u)}$, we have $E(v)\subset E(u)$. Suppose that $E(v)=E(u)=:E$, with $u\neq 0$. As $\overline{G(u)}=\Phi_u\big(\overline{G_{|E}}\big)$, there is $C\in\overline{G_{|E}}$ such that $v=Cu$. Since $v$ is cyclic for $G_{|E}$, there is $D\in\mathrm{Vect}(G_{|E})$ with $u=Dv$ (Proposition \ref{p:41}). Then $DCu=u$, so $DC=I_E$ and $C\in\overline{G_{|E}}\cap\mathrm{GL}(E)$. This set is a group, hence $C^{-1}\in\overline{G_{|E}}$ and $u=C^{-1}v\in\overline{G(v)}$. Therefore $\overline{G(v)}=\overline{G(u)}$, a contradiction. This proves \eqref{eq:dim}.
	
	Consequently, if $\overline{G(u_0)}\subsetneq\overline{G(u_1)}\subsetneq\dots\subsetneq\overline{G(u_k)}$, then $0\leq\dim E(u_0)<\dim E(u_1)<\dots<\dim E(u_k)\leq n$, so $k\leq n$. Hence $\mathrm{ht}_{\C^n}(G)\leq n$. \\
	If $G\subset\mathrm{GL}(n,\C)$ and $\overline{G}\cap\mathrm{GL}(n,\C)$ is a group, then Corollary \ref{C:0144} follows from Proposition \ref{P:strong}.
\end{proof}

\begin{rem} \label{R:414} The assumption ``$\overline{G}\cap\mathrm{GL}(n,\C)$ is a group'' alone does not bound the height. Let $G$ be as in Example \ref{E:sharp}. Then $\overline{G(2^ke_1)}=\{2^je_1:\ j\geq k\}$, $k\in\Z_+$, is a strictly decreasing sequence of orbit closures, so $\mathrm{ht}_{\C^2}(G)$ is infinite.
\end{rem} 

\begin{proof}[Proof of Corollary \ref{C:19}]
	By Proposition \ref{P:strong}, for every $u\neq 0$, $\overline{G_{|E(u)}}\cap \mathrm{GL}(E(u))$ is a group, hence \eqref{eq:dim} holds. Choose $u\in\C^n\backslash\{0\}$ such that $\dim E(u)$ is minimal, and let $v\in\overline{G(u)}\backslash\{0\}$. Then $E(v)\subset E(u)$, so $E(v)=E(u)$ by the choice of $u$, and $\overline{G(v)}=\overline{G(u)}$ by \eqref{eq:dim}. Since $G\subset\mathrm{GL}(n,\C)$, the set $\C^n\backslash\{0\}$ is $G$-invariant, and therefore $\overline{G(u)}\backslash\{0\}$ is a minimal set in $\C^n\backslash\{0\}$.
\end{proof}

\subsection{\bf Examples}

\begin{exe}\label{E:01t}
	Let  $G = \{ 2^k: k \in \mathbb{Z}_+ \}$ be the sub-semigroup of $\mathbb{C}^*$ generated by $2$. Then $G$ is not orbital minimal in $\mathbb{C}^*$.
	\medskip
	
	Indeed, in this case $U_G=U=\mathbb{C}^*$ and $G$ is closed in $\mathbb{C}^*$. Then $\overline{G}\cap \mathbb{C}^*=G$ which is not a group. Moreover, every $u\in \mathbb{C}^*$ is a cyclic vector of $G$. Hence $G$ is cyclic and, by Corollary \ref{C:global_o-minimal}, $G$ is not orbital minimal in $\C^{*}$.
\end{exe}

\begin{exe}\label{e:8n} Let $G$ be the sub-semigroup of $\mathbb{C}$ generated by
	$a_{1} = e^{2\pi}$, $a_{2} = e^{-2(\sqrt{2}+i\sqrt{3})\pi}$. Then
	$G$ is orbital minimal in $\mathbb{C}^*$.
\end{exe}

Indeed, since $n=1$, we have $U_G=U=\C^*$. Moreover, by \cite[Example 4.2]{aAhM24},
$\overline{G}=\C$, so
$\overline{G}\cap\C^*=\C^*$,
which is a group. Therefore, Corollary \ref{CCTH:30} implies that
$G$ is orbital minimal in $\C^*$.

\begin{exe}\label{E:01n} Let $G$ be the abelian semigroup generated by $$A = \mathrm{diag}(e^{2i\pi\alpha_1}, \dots, e^{2i\pi\alpha_n})$$ with $1, \alpha_1, \dots, \alpha_n$ are linearly independent over $\mathbb{Q}$. Then $G$ is orbital minimal in $(\mathbb{C}^*)^n$ and cyclic.
\end{exe}

\begin{proof}  Here $G$ is not a group and by Kronecker's theorem, $\overline{G}=(\mathbb{S}^1)^n$, where $(\mathbb{S}^1)^n=\{\operatorname{diag}(e^{i\alpha_1},\ldots,e^{i\alpha_n}):\alpha_1,\ldots,\alpha_n\in\mathbb{R}\}$ identified to the $n$-torus. Thus $\overline{G}\cap\textrm{GL}(n,\mathbb C)=(\mathbb{S}^1)^n$ is a group. Therefore, by Corollary~\ref{CCTH:30}, $G$ is orbital minimal in $U_G=U=(\C^{*}){}^n$. Here $G$ is cyclic; every $u\in U$ is a cyclic vector of $G$.
\end{proof}

\begin{exe} \label{ex:ominimal-non-cyclic}
	Let $G$ be the abelian sub-semigroup of $\mathcal M_3(\mathbb C)$ generated by
	$
	A,\ B,\ B_i,\ C,\ C^{-1}$, where 
	$$
	A=I_3+\alpha N_1,\
	B=I_3+N_1,\
	B_i=I_3+iN_1,\
	C=I_3+N_2,$$
	with 	\[
	N_1=
	\begin{bmatrix}
		0&0&0\\
		0&0&0\\
		1&0&0
	\end{bmatrix},
	\quad
	N_2=
	\begin{bmatrix}
		0&0&0\\
		0&0&0\\
		0&1&0
	\end{bmatrix},
	\]
	and $\alpha=a+ib\in\C$, such that \(a,b<0\) with \(1,a,b\) linearly independent over $\Q$. Then $G$ is orbital minimal in $\C^*\times\C^2$, but not cyclic.
\end{exe}

\begin{proof}
	Since $N_1^2=N_2^2=N_1N_2=N_2N_1=0$, all the generators commute. Moreover, for $k,n,p\in\Z_+$ and $m\in\mathbb Z$, we have
	\[
	A^k=I_3+k\alpha N_1,\quad
	B^n=I_3+nN_1,\quad
	B_i^p=I_3+piN_1,\quad
	C^m=I_3+mN_2.
	\]
	Consequently,
	\[
	G=
	\left\{
	\begin{bmatrix}
		1&0&0\\
		0&1&0\\
		k\alpha+n+pi&m&1
	\end{bmatrix}
	:
	k,n,p\in\Z_+,\ m\in\mathbb Z
	\right\}.
	\]
	Equivalently, $G=\{I_3+zN_1+mN_2:z\in D_\alpha,\ m\in\mathbb Z\}$, where $$D_\alpha=\alpha\Z_+ + \Z_+ + i\Z_+.$$ We have
	\[
	D_\alpha=
	\left\{
	(ka+n)+i(kb+p):
	k,n,p\in\mathbb Z_+
	\right\}.
	\]
	Since $a,b<0$ and $1,a,b$ are linearly independent over $\mathbb{Q}$, the set $\mathbb N[a,b]^T+\mathbb N^2$ is dense in $\mathbb R^2$ by Kronecker's theorem and so $D_\alpha$ is dense in $\mathbb C$. It follows that
	\[
	\overline G=
	\left\{
	I_3+zN_1+mN_2:
	z\in\mathbb C,\ m\in\mathbb Z
	\right\}.
	\]
	Equivalently,
	\[
	\overline G=
	\left\{
	\begin{bmatrix}
		1&0&0\\
		0&1&0\\
		z&m&1
	\end{bmatrix}
	:
	z\in\mathbb C,\ m\in\mathbb Z
	\right\}.
	\]
	
	Every element of $\overline G$ is invertible, since
	\[
	(I_3+zN_1+mN_2)^{-1}
	=
	I_3-zN_1-mN_2.
	\]
	Hence $\overline G\cap\operatorname{GL}(3,\mathbb C)=\overline G$ is a group. By Corollary~\ref{CCTH:30}, $G$ is orbital minimal in $U=\mathbb C^*\times\mathbb C^2$. On the other hand, $G$ has no cyclic vector in $U$. Indeed, for every $u=[u_1,u_2,u_3]^T\in U$, \\
	\[
	G(u)=
	\left\{
	\begin{bmatrix}
		u_1\\
		u_2\\
		u_3+(k\alpha+n+pi)u_1+mu_2
	\end{bmatrix}
	:
	k,n,p\in\Z_+,\ m\in\mathbb Z
	\right\}.
	\]
	Therefore, $E(u)=\operatorname{Vect}(G(u))\subset\operatorname{Vect}\{u,e_3\}$. Since $u_1\neq 0$, $u$ and $e_3$ span a vector subspace of dimension $2$, so $E(u)\neq\mathbb C^3$. We conclude that $G$ is not cyclic.
\end{proof}

\subsection{A further result}

\begin{prop}\label{CCDJHG:30} Let $G$ be an abelian sub-semigroup of $\mathcal{K}^*_{\eta}(\C)$, where $\eta = (n_{1},\dots,n_{r})$ is a partition of $n$. We let $$G_k=\{A_k: A=\textrm{diag}(A_1,\dots,A_k,\dots, A_r)\in G\}$$ the sub-semigroup of $\mathbb{T}_{n_k}(\C)$. If $G$ is orbital minimal in $U$, then for every $1\leq k\leq r$, $G_k$ is orbital minimal in $U_k:=\C^*\times\C^{n_k-1}$.
\end{prop}

\begin{proof}
	Let $v_k\in U_k$, let $u=[u_1,\dots,u_r]^T$ with $u_k=v_k$ and $u_j=e_{\eta,j}$ for $j\neq k$, so that $u\in U$. Set $E:=E(u)$ and $E_k:=\mathrm{Vect}(G_k(v_k))$, and let $\pi_k:\C^n\To\C^{n_k}$ be the projection on the $k$-th block. Then $\pi_k(E)=E_k$ and $\pi_k\circ A=A_k\circ\pi_k$ for every $A\in G$.
	
	By Theorem \ref{TTH:30}, $\overline{G_{|E}}\cap\mathrm{GL}(E)$ is a group. Let $A\in G$. Since $A$ is invertible and $A(E)\subset E$, $A_{|E}$ belongs to this group, hence so does $(A_{|E})^{-1}$: there is a sequence $(B_m)_{m\geq 1}$ in $G$ with $B_{m|E}\to (A_{|E})^{-1}$. Let $y\in E_k$ and choose $x\in E$ with $\pi_k x=y$. Then
	$$(B_m)_k\, y=\pi_k(B_m x)\longrightarrow \pi_k(A^{-1}x)=A_k^{-1}y.$$
	Thus $(A_{k|E_k})^{-1}$ belongs to $T_k:=\overline{(G_k)_{|E_k}}$.
	
	Now let $C\in T_k\cap\mathrm{GL}(E_k)$ and let $(C_m)_{m\geq 1}$ be a sequence in $(G_k)_{|E_k}$ with $C_m\to C$. We have $C_m^{-1}\in T_k$ and $C_m^{-1}\to C^{-1}$, so $C^{-1}\in T_k$. Since $T_k$ is stable under multiplication, $T_k\cap\mathrm{GL}(E_k)$ is a group. As $E_k=\mathrm{Vect}(G_k(v_k))$ and $v_k\in U_k$ is arbitrary, Theorem \ref{TTH:30} implies that $G_k$ is orbital minimal in $U_k$.
\end{proof}

\begin{rem*} The assumption $G\subset\mathcal{K}^*_{\eta}(\C)$ cannot be removed. The semigroup $G$ of Example \ref{E:sharp} is contained in $\mathcal{K}_{(1,1)}(\C)$ and is orbital minimal in $U=(\C^*)^2$: for $u=(a,b)\in U$, the set $G(u)=\{u\}\cup\{(2^ka,0):\ k\in\N\}$ is closed, hence $\overline{G(u)}\cap U=\{u\}$. So $G(u)$ is minimal in $U$. However, $G_1=\{2^k:\ k\in\Z_+\}$ is not orbital minimal in $\C^*$ (Example \ref{E:01t}).
\end{rem*}
\medskip

\begin{exe}\label{E:01}
	Let $G$ be the abelian semigroup generated by \\
	$A = \text{diag}(A_1, A_2, A_3)$ and $B = \text{diag}(B_1, B_2, B_3)$ with
	\[
	A_1 = \begin{bmatrix} 1 & 0 \\ 1 & 1 \end{bmatrix}, \quad
	A_2 = \begin{bmatrix} 3 & 0 \\ 1 & 3 \end{bmatrix}, \quad
	A_3 = \begin{bmatrix} 2 & 0 \\ 1 & 2 \end{bmatrix},
	\]
	and $B_1=A_1^{-1}, B_2=A_2, B_3=A_3^{-1}$. Then $G$ is cyclic and not orbital minimal in $U=(\C^{*}\times \C)^3$.
\end{exe}

\begin{proof}
	Let $G_k$ be the semigroup generated by $A_k$ and $B_k$, for
	$k=1,2,3$. The vector $[1,0]^T$ is a cyclic vector of each $G_k$. Since the pairs of eigenvalues $(1,1)$, $(3,3)$ and $(2,\frac12)$ of $(A_k,B_k)$ are distinct, we have $\mathrm{Vect}(G)=\mathrm{Vect}(G_1)\oplus\mathrm{Vect}(G_2)\oplus\mathrm{Vect}(G_3)$, so $u_\eta=[1,0,1,0,1,0]^T$ is a cyclic vector of $G$. Now $\overline{G_2}\cap\mathrm{GL}(2,\C)=G_2$ is not a group, so by Corollary \ref{C:global_o-minimal}, $G_2$ is not
	orbital minimal in $\C^*\times\C$. Since $G\subset\mathrm{GL}(6,\C)$, Proposition \ref{CCDJHG:30} yields that $G$ is not orbital minimal in
	$U$. Notice that $\overline{G}\cap \mathrm{GL}(6,\C)$ is not a group.
\end{proof}

\vskip 0,4 cm

\textit{AI use}. The authors used AI (model Claude) in revising the original version of this paper and improving the clarity and exposition of the text.
The authors take full responsibility for the mathematical content for the final version of the
paper.
\\

\textit{Funding.} No funding was received for this research.
\\

\textit{Acknowledgements.}
This work was supported by the research unit: ``Dynamical systems and their applications'' [UR17ES21], University of Carthage, Faculty of Science of Bizerte, Tunisia.
\vskip 0,4 cm

\bibliographystyle{amsplain}

\begin{thebibliography}{9}

\bibitem{aAhM05} A. Ayadi and H. Marzougui, \emph{Dynamic of abelian subgroups of GL(n, $\C$): a structure Theorem}, Geometriae Dedicata, \textbf{116} (2005), 111--127.
    \bibitem{aAhM14} A. Ayadi and H. Marzougui, \emph{Abelian semigroups of matrices on $\C^n$ and hypercyclicity}, Proc. Edinb. Math. Soc. \textbf{57} (2014), 323--338.
   \bibitem{aAhM24} A. Ayadi and H. Marzougui, \textit{Minimality and non-existence of non-zero finite orbits for abelian linear semigroups}, Proc. Indian Acad. Sci. (Math. Sci.) (2024) \textbf{134}:7.


\bibitem{DFSAN} F. Dal’bo and A.N. Starkov, \emph{ On a classification of limit points of infinitely generated Schottky groups}, J. Dynam. Control Systems \textbf{6}(4) (2000), 561--578.
		
\bibitem{KMS} M.S. Kulikov, \emph{Schottky-type and minimal sets of horocycle and geodesic flows},
Sbornik Mathematics \textbf{195} (1) (2004), 35--64.


\end{thebibliography}
\vskip 0,7 cm

\end{document}